\documentclass[10pt]{article}
\usepackage[utf8]{inputenc}
\usepackage[english]{babel}
\usepackage[T1]{fontenc}
\usepackage{lmodern}
\usepackage{amsmath}
\usepackage{amsfonts}
\usepackage{amssymb}
\usepackage{amsthm}
\usepackage{enumerate}
\usepackage{mathtools}
\usepackage{verbatim}
\usepackage{setspace}
\usepackage[unicode=true]{hyperref}
\usepackage{colonequals}
\usepackage[dvipsnames]{xcolor}
\usepackage{tikz}
\usetikzlibrary{arrows}
\usetikzlibrary{
	positioning,
	decorations.markings
}
\usepackage{microtype}
\usepackage{csquotes}
\DisableLigatures{encoding = *, family = *}
\newcommand{\F}{\mathbb{F}}

\newcommand{\Z}{\mathord{\mathbb{Z}}}

\newcommand{\Q}{\mathord{\mathbb{Q}}}

\DeclareMathOperator{\End}{End}
\DeclareMathOperator{\ann}{Ann}
\DeclareMathOperator{\Homo}{Hom}

\DeclareMathOperator{\JRej}{JRej}

\DeclareMathOperator{\Deltahakmi}{\widehat{\Delta}}
\DeclareMathOperator{\nablahakmi}{\widehat{\nabla}}

\newcommand{\nablawelle}{%
	\overset{\smash{\raisebox{-0.4ex}{$\scriptstyle\sim$}}}{\nabla}%
}
\newcommand{\nablawelledual}{%
	\overset{%
		\smash{\raisebox{-0.4ex}{%
				\shortstack{%
					$\scriptstyle\sim$\\[-1ex]
					$\scriptstyle\sim$%
				}%
		}}%
	}{\nabla}%
}
\newcommand{\nablawelledualheading}{%
	\overset{%
		\smash{\raisebox{-0.4ex}{%
				\shortstack{%
					$\scriptstyle\sim$\\[-0.7ex]
					$\scriptstyle\sim$%
				}%
		}}%
	}{\nabla}%
}

\DeclareMathOperator{\id}{id}
\DeclareMathOperator{\bi}{Im}
\DeclareMathOperator{\tot}{Tot}
\DeclareMathOperator{\RAD}{RAD}
\DeclareMathOperator{\rad}{Rad}
\DeclareMathOperator{\drad}{D-Rad}

\DeclareMathOperator{\submod}{\hookrightarrow}

\newtheorem{satz}{Theorem}[section]
\newtheorem{defe}[satz]{Definition}
\newtheorem*{defe*}{Definition}

\newtheorem{kor}[satz]{Corollary}
\newtheorem{prop}[satz]{Proposition}
\theoremstyle{definition}
\newtheorem{bsp}[satz]{Example}
\newtheorem{bspe}[satz]{Examples}
\title{The One-sided Semi-ideal $\nablawelle$ in $\cal{MOD}$-$R$: On Its Role and Its Dual $\nablawelledualheading$\\[10pt] \small{In memory of Friedrich Kasch on the 10th anniversary of his passing}}
\author{%
	\begin{tabular}{c}
		N. Wittig and W. Schneider
		\\[1pt]
	\end{tabular}%
}
\date{}
\tikzset{
	inclusiononly/.style={
		draw=none,
		postaction={
			decorate,
			decoration={
				markings,
				mark=at position 0.5 with {
					\node[rotate=\pgfdecoratedangle, scale=1.2] {\(\subset\)};
				}
			}
		}
	}
}
\tikzset{
	submodonly/.style={
		draw=none,
		postaction={
			decorate,
			decoration={
				markings,
				mark=at position 0.5 with {
					\node[rotate=\pgfdecoratedangle, scale=1.2] {\(\submod\)};
				}
			}
		}
	}
}
\tikzset{
	submodleftonly/.style={
		draw=none,
		postaction={
			decorate,
			decoration={
				markings,
				mark=at position 0.5 with {
					\node[rotate=\pgfdecoratedangle, scale=1.2] {\(\hookleftarrow\)};
				}
			}
		}
	}
}
\tikzset{
	Rightarrow/.style={
		draw=none,
		postaction={
			decorate,
			decoration={
				markings,
				mark=at position 0.5 with {
					\node[rotate=\pgfdecoratedangle, scale=1.2] {\(\Rightarrow\)};
				}
			}
		}
	}
}
\tikzset{
	Nichtrightarrow/.style={
		draw=none,
		postaction={
			decorate,
			decoration={
				markings,
				mark=at position 0.5 with {
					\node[rotate=\pgfdecoratedangle, scale=1.2] {\(\not\Rightarrow\)};
				}
			}
		}
	}
}

\begin{document}
	
	\maketitle
	\begin{abstract}
		In the category $\mathcal{MOD}$-$R$ of unital right $R$-modules over an associative ring $R$ with identity, the research on semi-ideals is becoming increasingly widespread. In this paper we introduce a new left semi-ideal $\nablawelle$ and show that it lies between the semi-ideals $\nablahakmi$ and $\tot$, introduced by H. Hakmi (cf. \cite{hakmi:2014}) and F. Kasch (cf. \cite{kaschschneider:1992}) respectively. Motivated by the similarities between the definitions of $\nablawelle$ and $\nablahakmi$, we investigate conditions under which the equality $\nablawelle(A,B)=\nablahakmi(A,B)$ holds for right $R$-modules $A$ and $B$. We also study the dual construction $\nablawelledual$, which is a right semi-ideal in $\mathcal{MOD}$-$R$. Using this dual construction, we introduce a semi-ideal $\nablawelle(R)=\nablawelledual(R)$ in associative unital rings.
	\end{abstract}
	\section{\texorpdfstring
		{The left semi-ideal $\nablawelle$ and its inclusion between
			$\nablahakmi$ and $\tot$}
		{The left semi-ideal ∇̃ and its inclusion between ∇̂ and Tot}}
	We begin by defining \enquote*{semi-ideal in $\cal MOD$-$R$}.Here we use the following standard notations: for right $R$-modules $A,B$ $\Homo_R(A,B)$ is the set of all right $R$-modulehomomorphisms $f\colon A\to B$; in the case $A=B$ we have the endomorphism ring $\End_R(A)=\Homo_R(A,A)$.
	\begingroup
	\renewcommand{\thefootnote}{}
	\footnotetext{2020 Mathematics Subject Classification:
		16D25, 16D70\\
	 Key words and phrases. Semi-ideals on the basis of annihilators, substructures of rings and modules, Total, Dualradical (in the sense of Schneider and Wittig), Hakmi semi-ideals, Jacobson radical}
	\endgroup
	\begin{defe}
		Assume for each pair $A, B$ of right $R$-modules a non-empty subset ${\cal I}(A,B)$ of $\Homo_R(A,B)$. The class $\cal I$ consisting of all these ${\cal I}(A,B)$ is called a \enquote*{semi-ideal in $\cal MOD$-$R$} if $\cal I$ is multiplicatively closed on both sides, that is: 
		for all right $R$-modules $A, B, M$ and $N$, if $f\in {\cal I}(A,B)$, then 
		\[hfg\in {\cal I}(M,N)\]
		for all $g\in \Homo_R(M,A)$ and $h\in \Homo_R(B,N)$
	\end{defe}
	
	A \enquote*{left semi-ideal in $\cal{MOD}$-$R$} is also multiplicatively closed, but only on the left side, that is:\\
	for all right $R$-modules $A, B$ and $N$, if $f\in {\cal I}(A,B)$, then $hf\in {\cal I} (A,N)$ for all $h\in \Homo_R(B,N)$. Analogously a \enquote*{right semi-ideal in $\cal MOD$-$R$} is only multiplicatively closed on the right side.\\
	\newline
	A one-sided semi-ideal or a semi-ideal $\cal I$ need not be additvely closed. However, a one-sided semi-ideal or a semi-ideal $\cal I$ can be additively closed, that is:\\
	for all right $R$-modules $A, B$, if $f,g\in {\cal I}(A,B)$, then $f+g\in {\cal I} (A,B)$. Tn this cas $\cal I$ is called a \enquote*{one-sided ideal} or an \enquote*{ideal} respectively.
	Examples of semi-ideals that are crucial for our paper are $\nablahakmi$ and $\tot$ (for $\nablahakmi$ see \cite{hakmi:2014}, for $\tot$ see \cite{kaschschneider:1992}).
	\begin{enumerate}
		\item The Hakmi-cosingular semi-ideal $\nablahakmi$:
		\begin{align*}
			\nablahakmi(A,B)\coloneqq&\left\{ f\in \Homo_R(A,B)~\middle\lvert~ \forall g \in \Homo_R(B,A)\colon \bi (\id_A-gf)=A \right\}\\
			=&\left\{ f\in \Homo_R(A,B)~\middle\lvert~ \forall g \in \Homo_R(B,A)\colon \bi (\id_B-fg)=B \right\}
		\end{align*}
		\item The total $\tot$:
		\begin{align*}
			\tot(A,B)\coloneqq&\left\{ f\in \Homo_R(A,B)~\middle\lvert~ f \text{ is not partially invertible} \right\}
		\end{align*}
			$f \in \Homo_R(A,B)$ is called \emph{partially invertible} if there exists $g\in \Homo_R(B,A)$ such that $gf$ is a non-zero idempotent in $\End_R(A)$. Equivalently, there exists $h\in \Homo_R(B,A)$ such that $fh$ is a non-zero idempotent in $\End_R(B)$.
	\end{enumerate}
	Also $\Deltahakmi$ and $\RAD$ shall be mentioned (for $\Deltahakmi$ see \cite{hakmi:2014}, for $\RAD$ see \cite{kaschschneider:1992} and \cite{kasch:2004}).
	\begin{enumerate}
		\item[3.] The Hakmi-singular semi-ideal $\Deltahakmi$:
		\begin{align*}
			\Deltahakmi(A,B)\coloneqq&\left\{ f\in \Homo_R(A,B)~\middle\lvert~ \forall g \in \Homo_R(B,A)\colon \ker (\id_A-gf)=\{0_A\} \right\}\\
			=&\left\{ f\in \Homo_R(A,B)~\middle\lvert~ \forall g \in \Homo_R(B,A)\colon \ker (\id_B-fg)=\{0_B\} \right\}
		\end{align*}
		\item[4.] The radical $\RAD$:
		\begin{align*}
			\RAD(A,B)\coloneqq & \left\{ f\in \Homo_R(A,B)~\middle\lvert~ \forall g \in \Homo_R(B,A)\colon gf \in \rad(\End_R(A)) \right\}\\
			=& \left\{ f\in \Homo_R(A,B)~\middle\lvert~ \forall g \in \Homo_R(B,A)\colon fg \in \rad(\End_R(B)) \right\}			
		\end{align*}
		Here, $\rad(\End_R(A))$ denotes the Jacobson radical of $\End_R(A)$.
	\end{enumerate}
	The following relationships are well-known for quite a while (\cite{hakmi:2014}, \cite{kaschschneider:1992}, \cite{kasch:2004}):\\
	$\RAD \subset \tot$, that is $\RAD(A,B) \subset \tot(A,B)$ for all right $R$-modules $A,B$, and 
	$(\Deltahakmi\cap \nablahakmi)\subset \tot$, that is $\Deltahakmi \subset \tot $ and $\nablahakmi \subset \tot$. 
	Recently N. Wittig in \cite{DissNWittig} pointed out that
	\[ \Deltahakmi \cap \nablahakmi =\RAD, \]
	The occuring $\ker(\id_A-gf)$ in the definitiopn of $\Deltahakmi$ can be seen as the right annihilator of $id_A -gf$ in $A$ for which we use the short notation $\ann^{ri}_A(\id_A-gf)$. The annihilator perspective motivated us to replace \enquote*{ri(ght)} with \enquote*{l(eft)} and to replace \enquote*{$A$} with \enquote*{$\End_R(A)$}. This leads to the following definition.
	\begin{defe}\label{def:Nablawelle}
		Let $A, B$ be right $R$-modules and $T\coloneqq \End_R(A)$:
		\[\nablawelle(A,B) \coloneqq \left\{f\in \Homo_R(A,B) ~\middle\lvert~ \forall g\in \Homo_R(B,A)\colon \ann^{l}_{T}(\id_A-gf)=\{0_T\}\right\}\]
	\end{defe}
	\noindent To prevent any misunderstanding, we explicitly state what $\ann_T(\id_A-gf)$ means:
	\begin{align*}
		\ann^{l}_{T}(\id_A-gf)\coloneqq \left\{\alpha\in T ~\middle\lvert~ \alpha (\id_A-gf)=0_T \right\}
	\end{align*}
	Obviously, the zero mapping from $A$ to $B$ is an element of $\nablawelle(A,B)$ for each pair $A,B$ of right $R$-modules. Therefore, in the spirit of definition 1.1.m it makes sense to take a closer look at the class $\nablawelle$ consisting of $\nablawelle(A,B)$. 
	\begin{prop}\label{prop:Nablawelle_Linkssemiideal}
		$\nablawelle$ is a left semi-ideal in $\cal{MOD}$-$R$.
	\end{prop}
	\begin{proof}
		As mentioned the zero homomorphism from $A$ to $B$ is an element of $\nablawelle(A,B)$, that is $\nablawelle(A,B)$ is not empty.\\
		Now let be $f$ in $\nablawelle(A,B)$, $N$ a right $R$-module and $h\in \Homo_R(B,N)$. Let further be $\alpha$ in $T = \End_R(A)$ with $\alpha(\id_A-g(hf))=0_T$ for all $g$ in $\Homo_R(N,A)$.\\Since $\alpha(\id_A-g(hf))=\alpha(\id_A-(gh)f)$ and $gh$ in $\Homo_R(B,A)$, it follows that $\alpha$ is an element of $\ann^l_T(\id_A-(gh)f)$ which is $\{0_T\}$. Hence, $\alpha=0_T$.
	\end{proof}
	We can show $\nablahakmi \subset \nablawelle \subset \tot$.
	\begin{prop}
		$\nablawelle \subset \tot$
	\end{prop}
	\begin{proof}
		Let $A, B$ be right $R$-modules and $f \in \nablawelle(A,B)$. Assume $f$ is not an element of $\tot(A,B)$, so $f$ is partially invertible. Then there exists $g\in \Homo_R(B,A)$ so that $gf$ is a non-zero idempotent in $T=\End_R(A)$. It follows \[gf(\id_A-gf)=gf-(gf)^2=0_T,\] which means $gf\in \ann^l_T(\id_A-gf)$. Since $f \in \nablawelle(A,B)$, it follows that $gf=0_T$, in contradiction to $gf\neq0_T$.
	\end{proof}
	\begin{prop}
		$ \nablahakmi \subset \nablawelle$
	\end{prop}
	\begin{proof}
		Let $A, B$ be right $R$-modules and $f \in \nablahakmi(A,B)$. Let $T=\End_R(A)$ and $g\in \Homo_R(A,B)$; we have to prove that $\ann^l_T(\id_A-gf)=\{0_T\}$. For this, let $\alpha \in T$ with $\alpha(\id_A-gf)=0_T$. It follows that \[\bi(\alpha(\id_A-gf))=\alpha(\bi(\id_A-gf)) =\{0_A\}.\]
		Since $f \in \nablahakmi(A,B)$, we have $\bi(\id_A-gf)=A$ and therefore $\alpha(A)=\bi(\alpha)=\{0_A\}$. Hence, $\alpha=0_T$.
	\end{proof}
	We have the ascending chain:
	\[\nablahakmi \subset \nablawelle \subset \tot\]
	In \cite{DissNWittig} N. Wittig has shown the existence of an associative unital ring $R$ such that $\nablahakmi$ and $\tot$ are distinct in $\cal{MOD}$-$R$.\\
	The following questions arises: Are there associative unital rings such that $\nablahakmi$ and $\nablawelle$, or, $\nablawelle$ and $\tot$, respectively, are distinct in $\cal MOD$-$R$? That is, are there right $R$-modules $A,B$ such that $\nablahakmi(A,B)\neq\nablawelle(A,B)$ or $\nablawelle(A,B)\neq\tot(A,B)$, respectively.
	\\
	\\
	In the following examples we will see that we have affirmative answers.
	\\
	\\
	We remember that for an associative unital ring $R$ the mapping \[\Phi_R\colon R \ni r\to r^{(l)}\in \End(R_R),\]where $r^{(l)}\colon R\ni x\mapsto rx \in R$, is a unital ring ismorphism.
	\begin{bspe}
		\begin{enumerate}
			\item Let $R=\Z$ and $A=B$ the right $R$-module $R$. Since for each $a\in \Z\setminus\{0\}$ $1^{(l)}-b^{(l)}a^{(l)}$ is not $1^{(l)}$ or $(-1)^{(l)}$ for inifinitely many $b\in \Z$,
			\[\nablahakmi(A,B)=\{0^{(l)}\}.\]\\ For each $a\in \Z\setminus\{1,-1\}$ $1^{(l)}-b^{(l)}a^{(l)}$ is not $0^{(l)}$ for all $b\in \Z$. Since $\Z$ is a ring without zero divisors,
			therefore $\nablawelle(A,B)$ contains all $a^{(l)}$ with $a\in \Z\setminus\{1,-1\}$. Since 
			$1^{(l)}-1^{(l)}1^{(l)}=0^{(l)}$ and $1^{(l)}-(-1)^{(l)}(-1)^{(l)}=0^{(l)}$ $\nablawelle(A,B)$ does not contain $1^{(l)}$ and $(-1)^{(l)}$. Hence, \[\nablawelle(A,B)=\left\{a^{(l)}~\middle\lvert~ a\in \Z\setminus\{1,-1\} \right\}\]
			\item Let $R$ be the trivial extension T$(\Z,\Q/\Z)$. First, we recall that addition in $R$ is defined componentwise and that multiplication in $R$ is defined as follows ($z,z' \in \Z$, $q,q'\in \Q$):
			\[(z,[q])(z',[q'])= (zz',z[q']+z'[q]).\]
			Let $A=B$ the right $R$-module $R$. We can show that $\left(2,\left[\frac{1}{2}\right]\right)^{(l)} \in \Homo_R(A,B)=\End_R(A)$ is an element of $\tot(A,B)$, but not of $\nablawelle(A,B)$.
			First, we show $\left(2,\left[\frac{1}{2}\right]\right)^{(l)}$ is in $\tot(A,B)$:
			
			Assume this is not true, then $\left(2,\left[\frac{1}{2}\right]\right)^{(l)}$ is partially invertible in $\Homo_R(A,B)$. Hence, there exists $\left(z,\left[q\right]\right)^{(l)}\in \Homo_R(B,A)$ such that 
			\begin{align*}
				\bigg(z,\left[q\right]\bigg)^{(l)}\left(2,\left[\frac{1}{2}\right]\right)^{(l)} = \left(2z, z\left[\frac{1}{2}\right]+2[q] \right)^{(l)}= \left(2z, \left[\frac{1}{2}z+2q\right] \right)^{(l)}
			\end{align*}
			is a non-zero idempotent in $\End_R(A)$. The only idempotents in $\Z$ are $0_{\Z}$ and $1_{\Z}$. Therefore, $2z$ must be either $0_{\Z}$ or $1_{\Z}$. Since $\frac{1}{2}\notin \Z$, this implies $z=0_{\Z}$. Consequently, $\left(0_{\Z},\left[2q\right]\right)$ must be a non-zero idempotent in $R$, which means:
			\[\left(0_{\Z},[0]\right)\neq\left(0_{\Z},\left[2q\right]\right)= \left(0_{\Z},\left[2q\right]\right)^2=\left(0_{\Z},[0]\right).\]
			We have reached a contradiction. Hence, $\left(2,\left[\frac{1}{2}\right]\right)^{(l)}\in \tot(A,B)$ is true.\\
			Now we show $\left(2,\left[\frac{1}{2}\right]\right)^{(l)}\notin \nablahakmi(A,B)\colon$\\
			For $s\coloneqq(2,[0])\in R$, $\ann^l_T\left(1_R^{(l)}-s^{(l)}\left(2,\left[\frac{1}{2}\right]\right)^{(l)}\right)$ contains the non-zero element $\left(0_{\Z},\left[-\frac{1}{3}\right]\right)^{(l)}$, since in $R$ holds
			\begin{align*}
				&\left(0_{\Z},\left[-\frac{1}{3}\right]\right) \left(\bigg(1_{\Z},\left[0\right]\bigg)- \bigg(2,[0]\bigg) \left(2,\left[\frac{1}{2}\right]\right)\right)\\
				&=\left(0_{\Z},\left[-\frac{1}{3}\right]\right)\left(\bigg(1_{\Z},\left[0\right]\bigg)- \left(4,2\left[\frac{1}{2}\right]\right)\right)\\
				&=\left(0_{\Z},\left[-\frac{1}{3}\right]\right)\bigg(-3,-\left[1\right]\bigg)= \left(0_{\Z},\left[-\frac{1}{3}\right]\right)\bigg(-3,\left[0\right]\bigg)\\
				&=\bigg(0_{\Z},\left[1\right]\bigg)=\bigg(0_{\Z},\left[0\right]\bigg).
			\end{align*}
		\end{enumerate}
	\end{bspe}
	\section{Situations of equality}
	Since the definitions of $\nablawelle$ and $\nablahakmi$ resemble each other, it is not surprising that $\nablahakmi\subset \nablawelle$ holds true. On the other hand, we found in $\cal MOD$-$\Z$ with $A=B=\Z$ a simple example for $\nablahakmi(A,B)\neq \nablawelle(A,B)$. Thus, it is natural to ask which conditions are sufficient for $\nablahakmi(A,B)=\nablawelle(A,B)$.\\
	We recall that a right $R$-module $A$ is a \emph{dual Rickart module} if the image of every endomorphism of $A$ is a direct summand of $A$.
	\begin{prop}\label{prop:DUAL_RICKERT_folgt_Nablahakmi=Nablawelle}
		Let $A, B$ be right $R$-modules. If $A$ is a dual Rickart module, then $\nablahakmi(A,B)$ and $\nablawelle(A,B)$ are equal.
	\end{prop}
	\begin{proof}
		We only have to show $\nablawelle(A,B) \subset \nablahakmi(A,B)$. Let $f\in \nablawelle(A,B)$ and assume $f\notin \nablahakmi(A,B)$. Then there exists $g\in \Homo_R(B,A)$ with $\bi(\id_A-gf)\neq A$. Since $A$ is a dual Rickart module, $\bi(\id_A-gf)$ is a direct summand of $A$. 
		\[A= \bi(\id_A-gf)\oplus U \]
		with a submodule $U\neq \{0_A\}$ of $A$. 
		Let $e\neq 0_T \in T\neq \End_R(A)$ the projection onto $U$ along $\bi(\id_A-gf)$. Then $e(\id_A-gf)=0_T$. Since $e\neq 0_T$, we have a contradiction to $f\in \nablawelle(A,B)$.   
	\end{proof}
	We recall that a right $R$-module $A$ is \emph{regular in the sense of G. Azumaya} if every cyclic submodule of $A$ is a direct summand of $A$.
	\begin{kor}\label{kor:CyclicRegMod:Hakmi=Welle}
			Let $A, B$ be right $R$-modules. If $A$ is a cyclic regular module (in the sense of G.Azumaya), then $\nablahakmi(A,B)$ and $\nablawelle(A,B)$ are equal.
	\end{kor}
	\begin{proof}
		Since $A$ is cyclic, the image of every $f \in \End_R(A)$ is also cyclic. Moreover, the regularity of $A$ in the sense of G. Azumaya implies that the image of every $f\in \End_R(A)$ is direct summand of $A$. Thus, we have shown that $A$ is a dual Rickart module. Now we can apply Proposition \ref{prop:DUAL_RICKERT_folgt_Nablahakmi=Nablawelle}.
	\end{proof}
	We provide some examples to illustrate the usefulness of the preceding results \ref{prop:DUAL_RICKERT_folgt_Nablahakmi=Nablawelle} and \ref{kor:CyclicRegMod:Hakmi=Welle}. However, the last of theses examples also shows that the dual Rickart property of $A$ is a suffcient but not a necessary condition.
	\begin{bspe}
		\begin{enumerate}
			\item Let $R$ be the ring of sequences of elements in a field $\F$ (componentwise multiplication). $R$ is von Neumann regular. $R_R$ is cyclic and regular in the sense of G. Azumaya. However, $R_R$ is not semisimple.
			\item In contrast to $1.$ the $\Z$-module $\Z(p^\infty)$ ($p$ is prime and $\Z(p^\infty)$ is the Prüfer-$p$-group) is a dual Rickart module that is neither cyclic nor regular in the sense of G. Azumaya. The fact that the $\Z$-module $\Z(p^\infty)$ is a dual Rickart module is due to the fact that $\End_{\Z}(\Z(p^\infty))$, which is ring-isomorphic to the ring of $p$-adic integers $\Z_{p}$, consists only of surjective endomorphisms, except for the zero endomorphism.
			\item In the case $\nablahakmi(A,B)=\nablawelle(A,B)$ $A$ need not be a Dual-Rickert-module. Let $R= \Z$, $A=\Z/4\Z$ and $B=2\Z/4\Z$. A is not a dual Rickart module because the image of $f\in \End_R(A)$ defined by $f([1])=[2]$ is not a direct summand of $A$. $\Homo_R(A,B)$ consists of the zero mapping and the codomain restriction of $f$ to $B$, $\Homo_R(B,A)$ consists of the zero mapping and the inclusion $\tau$ of $B$ into $A$. Because of $(\id_A-\tau f)([1])=-[1]$ the image of $\id_A-\tau f$ is $A$. So $f\in \nablahakmi(A,B)$ and therefore $\nablahakmi(A,B)=\Homo_R(A,B)$. Because of $\nablahakmi \subset \nablawelle$ follows $\nablahakmi(A,B) = \nablawelle(A,B)$
		\end{enumerate}
	\end{bspe}
	\section{\texorpdfstring
		{The Dual $\nablawelledual$: Properties and the
			$\nablawelle(R)=\nablawelledual(R)$ of an Associative Unital Ring $R$}
		{The Dual ∇̃̃: Properties and the
			∇̃(R)=∇̃̃(R) of an Associative Unital Ring R}}
	As the headline suggests, we want to introduce a $\nablawelle(R)$ for an associative unital ring $R$ on the basis of our definition for $\nablawelle$ in \ref{def:Nablawelle}. Allthough the concept \enquote*{semi-ideal in an associative unital ring} has been established for a longer time, we want to give the definition. 
	\begin{defe}
		Let $R$ be an associative unital ring and $I$ a subset of $R$. $I$ is called a \emph{semi-ideal} of $R$ if $I$ is muliplitaively closed that is: for all $r\in R$, if $r\in I$, then $trs\in I$ for all $s,t\in R$. 
	\end{defe}
	According to proposition \ref{prop:Nablawelle_Linkssemiideal}, for each right $R$-module $A$ $\nablawelle(A,A)$ is multiplcatively closed on the left side in the endomorphismenring $T\coloneqq\End_R(A)$. The following question arises: Is $\nablawelle(A,A)$ multiplcatively closed on the right side in $T$ as well?
	To answer this question we look at the dual $\nablawelledual$ of $\nablawelle$.
	\begin{defe}\label{def:Nablawelledual}
		Let $A, B$ be right $R$-modules and $S\coloneqq\End_R(B)$.
		\[\nablawelledual(A,B)\coloneqq\left\{f\in \Homo_R(A,B)~\middle\lvert ~ \forall g \in \Homo_R(B,A)\colon \ann_S^l(\id_B-fg)=\{0_S\} \right\}\]
	\end{defe}
	\begin{prop}\label{prop:Nablawelledual_Rechtssemiideal}
		$\nablawelledual$ is a right semi-ideal in $\cal MOD$-$R$.
	\end{prop}
	\begin{proof}
		$\nablawelledual(A,B)$ is not empty because the zero homomorphism $A\to B$ is an element of $\nablawelledual(A,B)$. Now let $f$ be in $\nablawelledual(A,B)$, $M$ be a right $R$-module, and $h$ be in $\Homo_R(M,A)$. Let further $\beta$ be in $S$ with $\beta(\id_B-(fh)g)=0_S$ for all $g$ in $\Homo_R(B,M)$. Because of $\beta(\id_B-(fh)g) =\beta(\id_B-f(hg))$ and $hg $ in $\Homo_R(B,A)$ follows $\beta \in \ann_S^l((\id_B-f(hg)))=\{0_S\}$.
	\end{proof}
	\begin{prop}\label{prop:Nablawelle(A,A)_gleichNabladoppelwelle(A,A)}
		$\nablawelle(A,A)$ and $\nablawelledual(A,A)$ are equal. $\nablawelle(A,A)=\nablawelledual(A,A)$ is semi-ideal of $\End_R(A)$.
	\end{prop}
	\begin{proof}
		First, we show that $\nablawelle(A,A)$ is contained in $\nablawelledual(A,A)$.
		Let $f$ be in $\nablawelle(A,A)$ and $g, \alpha$ in $T\coloneqq\End_R(A)$ with $\alpha(\id_A-fg)=0_T$; we have to deduce that $\alpha =0_T$. $\alpha(\id_A-fg)=0_T$ implies $\alpha=\alpha fg$. Furthermore, $\alpha(\id_A-fg)=0_T$ implies $\alpha f(\id_A-gf)=\alpha (f-fgf)=\alpha (\id_A-fg)f=0_Tf=0_T.$ Because $f\in \nablawelle(A,A)$, we must have $\alpha f =0_T$. Hence, $\alpha=\alpha fg=0_Tg=0_T$.\\
		The proof for the fact that $\nablawelledual(A,A)$ is contained in $\nablawelle(A,A)$ is analogous, but we include it for completeness. Let $f$ be in $\nablawelledual(A,A)$ and $g, \alpha$ in $T$ with $\alpha(\id_A-gf)=0_T$; again we have to deduce that $\alpha=0_T$. $\alpha(\id_A-gf)=0_T$ implies $\alpha=\alpha gf$. $\alpha g(\id_A-fg)=\alpha (g-gfg)=\alpha (\id_A-gf)g=0_Tg=0_T$ leads to $\alpha g =0_T$. Hence, $\alpha=\alpha gf=0_Tf=0_T$.\\ By propositions \ref{prop:Nablawelle_Linkssemiideal} and \ref{prop:Nablawelledual_Rechtssemiideal}, $\nablawelle(A,A)=\nablawelledual(A,A)$ is obviously a semi-ideal of $T$.
	\end{proof}
	Proposition \ref{prop:Nablawelle(A,A)_gleichNabladoppelwelle(A,A)} naturally suggests that $\nablawelledual$ and $\nablawelle$ could coincide in general, meaning that $\nablawelledual(A,B)=\nablawelle(A,B)$ for all right $R$-modules $A,B$. Indeed, remarkable connections can be proven, as the next proposition \ref{prop:monofolgtNablawelleinnereinander}, a kind of extension of \ref{prop:Nablawelle(A,A)_gleichNabladoppelwelle(A,A)}, underlines. Yet, equality of $\nablawelledual$ and $\nablawelle$ does not hold in general, as example \ref{bsp:nablawelle_ungleich_nablawelledual} will show.
	\begin{prop}\label{prop:monofolgtNablawelleinnereinander}
		Let $A$, $B$ be right $R$-modules. 
		\begin{enumerate}
			\item If $A$ has a submodule isomorphic to $B$, then 
			\begin{align*}
				\nablawelle(A,B) \subset \nablawelledual(A,B).
			\end{align*}
			\item If $B$ has a submodule isomorphic to $A$, then 
			\begin{align*}
				\nablawelledual(A,B) \subset \nablawelle(A,B).
			\end{align*}
		\end{enumerate}
	\end{prop}
	\begin{proof} We will use the notation $T\coloneqq \End_R(A)$ and $S\coloneqq \End_R(B)$. The two proofs are analogous. However, we provide both for completeness.
		\begin{enumerate}
			\item By assumptation we have a monomoprhism $h\colon B\to A$. Now let be $f\in \nablawelle(A,B)$. $g\in \Homo_R(B,A)$ and $\beta \in S$ with $\beta (\id_B-fg)=0_S$. We have to deduce that $\beta=0_S$. $\beta (\id_B-fg)=0_S$ implies $\beta =\beta fg$. Furthermore, $\beta (\id_B-fg)=0_S$ implies
			\[h\beta f (\id_A-gf)=h\beta (f-fgf)=h\beta (\id_B-fg)f=h0_Sf=0_T.\]
			Because $f \in \nablawelle (A,B)$, we must have $h\beta f=0_T$. It follows that the image of $\beta f$ is contained in the kernel of $h$. Since the kernel of $h$ consists only of $0_A$,  $\beta f$ is the zero mapping from $A$ to $B$.
			Hence,
			$\beta=\beta fg=0_S.$
			
			\item By assumptation we have a monomoprhism $k\colon A\to B$. Now let be $f\in\nablawelledual(A,B)$, $g \in \Homo_R(B,A)$ and $\alpha\in T$ with $\alpha(\id_A-gf)=0_T$. We have to deduce that $\alpha=0_T$. $\alpha(\id_A-gf)=0_T$ implies $\alpha=\alpha gf$. Furthermore, $\alpha(\id_A-gf)=0_T$ implies 
			\[k\alpha g (\id_B-fg)=k\alpha (g-gfg) = k\alpha (1_A-gf)g=k0_Tg=0_S.\]
			Because $f\in \nablawelledual(A,B)$, we must have $k\alpha g=0_S$. Since ther kernel of $k$ consists only of $0_A$, $\alpha g$ is the zero mapping from $B$ to $A$. Hence,
			$\beta=\beta gf=0_T.$
		\end{enumerate}
		\end{proof}
	As mentioned, propostion \ref{prop:monofolgtNablawelleinnereinander} is akind of extension of proposition \ref{prop:Nablawelle(A,A)_gleichNabladoppelwelle(A,A)}. If $A,B$ are isomorphic right $R$-modules, $\nablawelle(A,B)\subset\nablawelledual(A,B)$ holds by 3.5.1 and $\nablawelledual(A,B)\subset\nablawelle(A,B)$ holds by 3.5.2; in total, we thus obtain $\nablawelle(A,B)=\nablawelledual(A,B)$. In the case $A=B$, $A$ and $B$ ar trivially isomorphic.\\
	\newline
	Naturally, at this point it would make sense to present the aforementioned example demonstrating that $\nablawelledual$ and $\nablawelle$ are distinct. However, as we also wish to incorporate the semi-ideals $\nablahakmi$ and $\tot$ into this example, we prefer to clarify the general position of $\nablawelledual$ with respect to $\nablahakmi$ and $\tot$ first.\\
	\newline
	We will show $\nablahakmi\subset\nablawelledual\subset\tot$, a property that als $\nablawelle$ fulfills. We have seen that the proposition \ref{prop:Nablawelledual_Rechtssemiideal} and its proof are analogous to the proposition \ref{prop:Nablawelle_Linkssemiideal} and the proof of \ref{prop:Nablawelle_Linkssemiideal}. This analogy is also mirrored in $\nablahakmi\subset\nablawelledual\subset\tot$ and the proofs of these relative positions.
	\begin{prop}
		$\nablawelledual \subset \tot$ 
	\end{prop}
	\begin{proof}
		Let $A,B$ be right $R$-modules and $f\in\nablawelledual (A,B)$. Assume $f$ is not an element of $\tot(A,B)$, so $f$ is partially invertible. Then there exists $g\in \Homo_R(A,B)$ so that $fg$ is a non-zero idempotent in $S\coloneqq\End_R(B)$. It follows \[fg(id_B-fg)=fg-(fg)^2=0_S,\]
		which means $fg\in \ann^l_S(\id_B-fg)$. Since $f\in \nablawelledual (A,B)$, it follows that $fg=0_S$, in contradiction to $fg\neq0_S$.
	\end{proof}
	
	\begin{prop}
		$\nablahakmi\subset\nablawelledual$
	\end{prop}
	\begin{proof}
		Let $A,B$ be right $R$-modules and $f\in \nablahakmi (A,B)$. Let $S\coloneqq \End_R(B)$ and $g\in\Homo_R(B,A)$; we have to prove that $\ann_S^l(id_B-fg)=\{0_S\}$. For this, let $\beta\in S$ with $\beta (\id_B-fg)=0_S.$
		It follows \[\bi(\beta (\id_B-fg))= \beta (\bi(\id_B-fg))=\{0_B\}.\] Since $f\in \nablahakmi (A,B)$, we have $\bi(\id_B-fg)=B$ and therefore $\beta(B)=\bi(\beta)=\{0_B\}$. Hence, $\beta=0_S$.
	\end{proof}
	Overall, we have:
	\begin{center}
		\begin{tikzpicture}[node distance=3cm and 4.5cm, rotate=180]
			
			\node (Rad) at (0, 0) {\( \RAD \)};
			\node (Hakminabla) at ( 0, -1) {\( \nablahakmi \)};
			\node (Nablawelle) at ( -1, -2) {\( \nablawelle \)};
			\node (Nablawelledual) at (1 , -2) {\( \nablawelledual \)};
			\node (Tot) at (0, -3) {\( \cal TOT \)};
			
			\draw[inclusiononly] (Rad) -- (Hakminabla);
			\draw[inclusiononly] (Hakminabla) -- (Nablawelle);
			\draw[inclusiononly] (Nablawelle) -- (Tot);
			\draw[inclusiononly] (Nablawelledual) -- (Tot);
			\draw[inclusiononly] (Hakminabla)--(Nablawelledual);
			
		\end{tikzpicture}
	\end{center}
	Without any proof we just mention another obvious result for $\nablawelledual$:
	If $A,B$ are right $R$-modules and $B$ is a dual Rickart module, then $\nablahakmi(A,B)$ and $\nablawelledual(A,B)$ are equal.\\
	\newline
	We can now give an example of an unital associative ring $R$ and right $R$-modules $A,B$ that demonstrates more than just the distinctness of $\nablawelle(A,B)$ and $\nablawelledual(A,B)$.
	\begin{bsp}\label{bsp:nablawelle_ungleich_nablawelledual}
		Let $R$ be $\Z$, $A=\Z$  and $B=\Z \oplus \Z/p\Z$, where $p$ is prime. 
		\begin{enumerate}
			\item[$\bullet$] Then 
			\begin{align*}
				T&\coloneqq \End_R(A)=\left\{\alpha^{(l)}~  \middle\lvert~\alpha \in \Z \right\} ,\\ &\text{ where } \alpha^{(l)} \colon A \ni z \mapsto \alpha z \in A, \\
				S&\coloneqq \End_R(B)=\bigg\{\beta_{a,b,c}~\bigg\lvert~a,b,c \in \Z\bigg\},\\
				&\text{where } \beta_{a,b,c}\colon B \ni (z_1,[z_2]) \mapsto (az_1,[b] z_1+[c] z_2) \in B,\\
				\Homo_R(A,B)&\,=\bigg\{f_{a,b}~\bigg\lvert~a,b \in \Z\bigg\},\\
				&\text{where } f_{a,b}\colon A \ni z \mapsto (a z,[b]z) \in B,\\
				\Homo_R(B,A)&\,=\bigg\{g_a~\bigg\lvert~a \in \Z\bigg\},\\
				&\text{where } g_a\colon B \ni (z_1,[z_2]) \mapsto az_1 \in A.
			\end{align*}
			We will show:
			\begin{align*}
				\nablawelle(A,B)&=\bigg\{f_{a,b}~\bigg\lvert  ~a\in \Z\setminus\{1,-1\} \bigg\}\\
				\nablawelledual(A,B)&=\bigg\{f_{a,b}~\bigg \lvert ~a\in p\Z \bigg \}
			\end{align*}
			\item[$\bullet$] First, we show that $\nablawelle(A,B)=\big\{f_{a,b}~\big\lvert~ a\in \Z\setminus\{1,-1\}\big\}$:
			Let $f_{a,b}$ be in $\Homo_R(A,B)$, $g_{a'}\in \Homo_R(B,A)$ and $z\in A$. Then \[(\id_A-g_{a'}f_{a,b})(z)= z-g_{a'}((az,[b]z))=z-a'az=(1-a'a)z,\] that is $\id_A-g_{a'}f_{a,b}= (1-a'a)^{(l)}$. Now let $\alpha^{(l)}\in T$ be such that $\alpha^{(l)}(1-a'a)^{(l)}=0_T$ for all $a'\in \Z$. Since $\Phi_{\Z}$ is a ring isomorphism, this is equivalent to $\alpha (1-a'a)=0_{\Z}$ for all $a'\in \Z$. Since $\Z$ has no zero divisors, it follows immediately that $f_{a,b}\in \nablawelle(A,B) $ iff $a$ is not a unit in $\Z$ (that is, $a\in \Z\setminus\{1,-1\}$).
			
			\item[$\bullet$] Now we show that $\nablawelledual(A,B)=\left \{f_{a,b} ~\middle \lvert ~a\in p\Z\right \}$. Let $f_{a,b}$ be in $\Homo_R(A,B)$, $g_{a'}\in \Homo_R(B,A)$, and $(z_1,[z_2])\in B$. Then
			\begin{align*}
				(\id_B -f_{a,b}g_{a'})((z_1,[z_2]))&= (z_1,[z_2])- f_{a,b}(a'z_1)= (z_1,[z_2])-(aa'z_1,[b]a'z_1)\\
				&= ((1-aa')z_1,[-ba']z_1+[1]z_2),
			\end{align*}
			that is $\id_B-f_{a,b}g_{a'}=\beta_{1-aa',-ba',1 }$. Now let be $\beta_{a'',b'',c''} \in S$ so that $\beta_{a'',b'',c''}(\id_B-f_{a,b}g_{a'})=0_S$ for all $a'\in \Z$.
			\begin{align*}
				\beta_{a'',b'',c''}&(\id_B-f_{a,b}g_{a'})((z_1,[z_2]))\\= &(a''(1-aa')z_1,[b''] (1-aa')z_1+ [c''][-ba']z_1+[c'']z_2)
			\end{align*}
			
			If $a\in \{1,-1\}$, this clearly becomes $(0,[0])$ for all $(z_1,[z_2])\in B$ if one chooses $a'=a,a''=1$, and $b''=c''=0$. Thus, $\nablawelledual(A,B)$ is contained in $\left\{f_{a,b}~\middle\lvert~ a\in \Z\setminus\{1,-1\}\right\}$.
			
			However, not all $f_{a,b}$ with $a\in \Z\setminus\{1,-1\}$ belong to $\nablawelledual(A,B)$. To show this, we focus on the two generators $(1,[0])$ and $(0,[1])$ of $B$:
			\begin{align*}
				\beta_{a'',b'',c''}(\id_B-f_{a,b}g_{a'})((1,[0]))&=(a''(1-aa'),[b''](1-aa')+ [c''][-ba'])\\
				\beta_{a'',b'',c''}(\id_B-f_{a,b}g_{a'})((0,[1]))&= (0,[c''])
			\end{align*}
			Assume that $a\in \Z\setminus\{1,-1\}$ and $(a''(1-aa'),[b''](1-aa')+ [c''][-ba'])=(0,[c''])=(0,[0])$ for all $a'\in \Z$. This implies $[c'']=[0]$ and $a''= 0$, because $a$ is not a unit in $\Z$. It follows that $[b''](1-aa')= [b''][1-aa']=[0]$ in $\Z/p\Z$. We immediately see that for $a\in \Z\setminus\{1,-1\}$ $f_{a,b}$ belongs to $\nablawelledual(A,B)$ iff $[a]$ is not a unit in the field $\Z/p\Z$ (that is, $a\in p\Z$).
		\end{enumerate}
	\end{bsp}
	Additionaly we want to remark: In \cite{DissNWittig} (Lemma 3.5.2 and Example 3.8.20) N. Wittig shows that $\nablahakmi(A,B)=\{f_{0,b}~\lvert~ b \in \Z \}$. $\tot(A,B)$ and $\nablawelle(A,B)$ are equal because $g_{a'}f_{a,b}=(a'a)^{(l)}$ is a non-zero idempotent in $T$ iff $a$ is a unit in $\Z$; so the partially invertible elements of $\Homo_R(A,B)$ are exactly the $f_{a,b}$ with $a\in \{1,-1\}$. We have the interesting situation that here $\nablawelledual(A,B)$ lies strictly between $\nablahakmi(A,B)$ and $\tot(A,B)$.\qed
	\\ \\
	The distinctness between $\nablawelle$ and $\nablawelledual$ is somewhat disappointing. Fortunately, by \ref{prop:Nablawelle(A,A)_gleichNabladoppelwelle(A,A)}, for every associative unital ring $R$ we have $\nablawelle (A,A)=\nablawelledual(A,A)$ for all right $R$-modules $A$. This allows us to achieve our stated goal: For each associative unital ring $R$, we can introduce a natural semi-ideal $\nablawelle (R)=\nablawelledual(R)$ of $R$. We will now proceed to do so.\\
	That $\nablawelle (A,A)=\nablawelledual(A,A)$ holds for all right $R$-modules $A$ was established in \ref{prop:Nablawelle(A,A)_gleichNabladoppelwelle(A,A)}. In \ref{prop:Nablawelle(A,A)_gleichNabladoppelwelle(A,A)}, we already deduced that $\nablawelle (A,A)=\nablawelledual(A,A)$ is thus a semi-ideal of $\End_R(A)$. We will now make another simple deduction.
	\begin{kor}\label{kor:Nablawelle(A,A)_Nablawelledual(A,A)_semiideal_von_END(A)}
		Let $A$ be a right $R$-module and $T\coloneqq\End_R(A)$.
		Then $\nablawelle(A,A)=\nablawelledual(A,A)=\nablawelle(T_T,T_T)=\nablawelledual(T_T,T_T)$.
	\end{kor}
	\begin{proof}
		We need only to prove that $\nablawelle(A,A)=\nablawelle(T_T,T_T)$.
		Since the ring isomorphism $\Phi_T\colon T\ni f\mapsto f^{(l)}\in \End(T_T)\eqqcolon D$ exists,
		we have the following description for $\nablawelle(T_T,T_T)=\nablawelledual(T_T,T_T)$:
		\begin{align*}
			\nablawelle(T_T,T_T)&= \left\{f^{(l)}\in D~\middle\lvert~ \forall g^{(l)}\in D\colon \ann^{l}_{D}(1_{T}^{(l)}-g^{(l)}f^{(l)})=\{0^{(l)}\}\right\}\\
			&= \left\{f\in T~\middle\lvert~ \forall g\in T\colon \ann^{l}_{T}(1_{T}-gf)=\{0_T\}\right\}_.
		\end{align*}  
		Obviously, $\nablawelle(A,A)$ and $\nablawelle(T_T,T_T)$ are equal.
	\end{proof}
	The corollary \ref{kor:Nablawelle(A,A)_Nablawelledual(A,A)_semiideal_von_END(A)} and its proof provide the basic idea for the following definitions.
	
	\begin{defe}
		Let $R$ be an associative unital ring, then we define
		\begin{align*}
			\nablawelle(R)&\coloneqq \left\{r\in R~\middle\lvert~ \forall s\in R\colon \ann^{l}_{R}(1_{R}-sr)=\{0_{R}\}\right\}_,\\
			\nablawelledual(R)&\coloneqq \left\{r\in R~\middle\lvert~ \forall s\in R\colon \ann^{l}_{R}(1_{R}-rs)=\{0_{R}\}\right\}_.
		\end{align*}
	\end{defe}
	\begin{kor}
		Let $R$ be an associative unital ring, then $\nablawelle(R)=\nablawelledual(R)$ is a semi-ideal of $R$.
	\end{kor}
	\begin{proof}
		Since the ring isomorphism $\Phi_R$ exists, we have, with $T\coloneqq\End(R_R)$,
		\begin{align*}
			\Phi_R(\nablawelle(R))&=\left\{r^{(l)}\in T~\middle\lvert~ \forall s^{(l)}\in T\colon \ann^{l}_{T}(1^{(l)}_{R}-s^{(l)}r^{(l)})=\{0_{T}\}\right\}\\
			&=\nablawelle(R_R,R_R)_.
		\end{align*}
		Analogously, we have $	\Phi_R(\nablawelledual(R))=\nablawelledual(R_R,R_R)$. By proposition \ref{prop:Nablawelle(A,A)_gleichNabladoppelwelle(A,A)} $\nablawelle(R_R,R_R)=\nablawelledual(R_R,R_R)$ is a semi-ideal of $T$. So $\nablawelle(R)=\Phi_R^{-1}(\nablawelle(R_R,R_R))=\Phi_R^{-1}(\nablawelledual(R_R,R_R))=\nablawelledual(R)$ is a semi-ideal of $R$.
	\end{proof}
	In 2011 W. K. Nicholson and Y. Zhou introduced in \cite{nicholson:2011} for an associative unital ring $R$ so called annihilator-small right ideals in $R$. They called a right ideal $A$ of $R$ annihilator small if $A + X=R$, $X$ a right ideal of $R$, implies $\ann_R^{l}(X)=\{0_R\}$. Especially they proved that for any $s$ in $R$, the cyclic right ideal $sR$ of $R$ is annihilator-small in $R$ iff $\ann_R^l(1_R-ts)=\{0_R\}$ for all $t\in R$, or equivalently, iff $\ann_R^l(1_R-st)=\{0_R\}$ for all $t\in R$. Nicholson and Zhou introduced the following subset $K_r$ of $R$:
	\[K_r=\left\{s\in R ~\middle\lvert~ sR \text{ is annihilator-small in $R$}~\right\}_.\] We see that our $\nablawelle(R)=\nablawelledual(R)$ and $K_r$ coincide. Nicholson and Zhou have already noted that $K_r$ is a semi-ideal in $R$.\\
	\newline
	The results obtained so far in this paper lead to the following important statement about associative unital rings.
	\begin{prop}\label{prop:Im_Ring_sind_nablawelle_ideal}
		In each associative unital ring $R$, we have the folowing ascending chain of semi-ideals:
		\begin{align*}
			\nablahakmi(R)&\subset\nablawelle(R)=\nablawelledual(R)\subset\tot(R),\\
			\text{ where } \nablahakmi(R)&=\{r\in R~\lvert~ \forall s\in R\colon (1-sr)R=(1-rs)R=R~\}  \\\text{and   }
			\tot(R)&=\{r\in R~\lvert ~ \forall s\in R\colon sr \text{ is not a non-zero idempotent}~\}\\
			&=\{r\in R~\lvert ~ \forall s\in R\colon rs \text{ is not a non-zero idempotent}~\}_.
		\end{align*}
	\end{prop}
	\section{Concluding Remarks}
	For a right $R$-module $A$ over an associative unital ring $R$ we have the $\End_R(A)$-$R$-bimodule isomorphism \begin{align*}
		\Psi_A\colon {_{\End_R(A)}\Homo_R(R,A)_R}&\to {_{\End_R(A)}A_R},\\
		f&\mapsto f(1_R).
		\intertext{The inverse $\End_R(A)$-$R$-bimodule isomorphism is }
		\Psi_A^{-1}\colon {_{\End_R(A)}A_R}&\to {_{\End_R(A)}\Homo_R(R,A)_R},\\
		a&\mapsto a^{(l)}, \\
		\text{where } \quad a^{(l)} \colon R &\to A,\\
		r&\mapsto ar.
	\end{align*}
	N. Wittig makes in \cite{DissNWittig} extensive use of $\Psi_A$. In our setting, the semi-subbimodules $\Psi_A\left(\nablahakmi(R,A)\right)$ and $\Psi_A\left(\tot(R,A)\right)$ of $A$, abbreviated by $\nablahakmi(A)$ and $\tot(A)$ respectively, are of particular interest, since $\nablawelle$ (as well as $\nablawelledual$) lies between $\nablahakmi$ and $\tot$. A semi-subbimodule $U$ of ${_{\End_R(A)}A_R}$ is defined by the fact that for all $u$ in $U$, for all $f$ in $\End_R(A)$ and for all $r$ in $R$ the properties $fu=f(u)\in U$ and $ur\in U$ hold. Since $\nablahakmi$ and $\tot$ are semi-ideals in $\cal MOD$-$R$ and $R$ and $\End_R(R)$ are isomorphic rings via $\Phi_R$, $\nablahakmi(A)$ and $\tot(A)$ are semi-submodules of $A$. If $A$ is the ring $R$ itself $\Psi_A^{-1}$ obviously coincides with $\Phi_R$ and $\nablahakmi(A)$ and $\tot(A)$ are $\nablahakmi(R)$ and $\tot(R)$ from proposition \ref{prop:Im_Ring_sind_nablawelle_ideal}.\\
	
	Over von Neumann regular rings $R$, which are pricesely the associative unital rings $R$ for which $R_R$ is a dual Rickart module, by proposition \ref{prop:DUAL_RICKERT_folgt_Nablahakmi=Nablawelle} $\Psi_A(\nablawelle(R_R,A_R))$ is a noteworthy semi-subbimodule of $_{\End_R(A)}A_R$ for every right $R$-module $A$, because $\Psi_A(\nablawelle(R_R,A_R))$ is equal to $\nablahakmi(A)$.	Of course, over any associative unital ring $R$ $\Psi_A(\nablawelle(R_R,A_R))$ (and also $\Psi_A(\nablawelledual(R_R,A_R))$) could be a considered, but we have only a left semi-submodule of ${_{\End_R(A)}A}$ (respectively a right semi-submodule of $A_R$).
	\\
	
	Although this is not the main focus of the present paper, we will briefly explain the increasing relevance of the  semi-submodules $\nablahakmi(A)$ and $\tot(A)$. In \cite{DissNWittig}, N. Wittig has shown the following hierarchy in right modules $A$ over an associative unitaly ring $R$:
	\[\rad(A)\subset \RAD(A) = \nablahakmi(A)\subset \Deltahakmi(A)\subset \tot(A) \]
	Here $\rad(A)$, often denoted by ${\cal J}(A)$ in the literature, is the familiar Jacobson radical of $A_R$, defined as the intersection of all maximal submodules of $A_R$, or equivalently, as the sum of all small submodules of $A_R$. Recall that a submodule $U$ of $A_R$ is called small if $U+V\neq A$ for all proper submodules $V$ of $A_R$. Moreover, the Jacobson radical $\rad(A)$ can be seen as ${\cal I}(A)$ with a suitable ideal $\cal I$ of ${\cal MOD}$-$R$.
	By Theorem 3.2.1 of \cite{DissNWittig}, this ideal $\cal I$ is the cosingular ideal $\nabla$ defined by \[\nabla(A,B)=\left\{f\in \Homo_R(A,B)~\middle\lvert~ \bi(f) \text{ is a small submodule if }B_R\right\}\]
	for right $R$-modules $A,B$. W. Schneider, who saw reason for a more detailed investigation of $\RAD(A)=\Psi_A(\RAD(R,A))$ in 2024, gave $\RAD(A)$ the name dual radical $\drad(A)$, since the dual module $\Homo_R(A,R)$ is crucial for $\drad(A)$. Furthermore, $\drad(A)$ is a subbimodule of $_{\End_R(A)}A_R$, and, moreover, $\drad(A)$ coincides with $\nablahakmi(A)$, as N. Wittig showed in \cite{DissNWittig}.	
	Finally, $\Deltahakmi(A)=\Psi_A(\Delta(R,A))$ is semi-subbimodule. In the ascending chain 
	\[\rad(A)\subset \drad(A) = \nablahakmi(A)\subset \Deltahakmi(A)\subset \tot(A)\]
	the inclusions $\subset$ are even strict inclusions that is in each case there exist an associative unital ring $R$ and a right $R$-module $A$ such that ${\cal I}_1(A)\neq {\cal I}_2(A)$ for adjacent ${\cal I}_1$ and ${\cal I}_2$ in the chain. 
	\\
	Although this goes beyond the scope of the present paper, we would like to point out that the chain of inclusions can be extended in an interesting way: the reject of $A$ with respect to $R/\operatorname{Rad}(R)$ lies strictly between the Jacobson radical $\rad(A)$ and the dual radical $\drad(A)$.
	N. Wittig has shown in (\cite{DissNWittig}, Theorem 3.3.11  ) that in the case "$A$ is projective" $\rad(A)$ and $\drad(A)$ coincide; in this case we have $\rad(A)=$Reject of $A$ with respect to $R/\rad(R)$$=\drad(A)$.
	\\
	\newline
	For the sake of completeness we also draw attention to a recent result by D. M. Dutta, A. M. Buhphang and M. B. Rege: From a completely different point of view, in \cite{dutta2026jtorsionlessmodules} they arrive at a notion which the denote by JReject $\JRej _A(R)$ and which coincides with our $\drad(A)$. \\
	\newline
	We would like to adress another matter as well. We mentioned that the definition of $\Deltahakmi$ motivated us to the definition of $\nablawelle$. In addition, we have $\nablahakmi(A)\subset \Deltahakmi(A)\subset\tot(A)$ for each right $R$-module $A$, which resembles $\nablahakmi(A)\subset\nablawelle(A)=\Psi_A(\nablawelle(R_R,A_R))\subset\tot(A)$ for each right $R$-module $A$. We want to demonstrate by an example that $\Deltahakmi$ and $\nablawelle$ are distinct.
	\begin{bsp}\label{bsp:Endbeispiel}
		Consider the ring $R$
		\begin{align*}
			R\coloneqq\begin{pmatrix}
				\Z & \Z/2\Z\\
				0&\Z/2\Z
			\end{pmatrix} \quad \text{ and }\quad r\coloneqq\begin{pmatrix}
			3 & [0]\\
			0& [0]
			\end{pmatrix}\in R.
		\end{align*}
	We will show that $r\in \nablawelle(R)$, but $r\notin \Deltahakmi(R)$ and $r\notin \nablahakmi(R)$. \\
	For arbitrary $x,y,z$ in $\Z$ is 
	\begin{align*}
		1_R- \begin{pmatrix}
			x & [y]\\
			0& [z]
		\end{pmatrix}\begin{pmatrix}
			3 & [0]\\
			0& [0]
		\end{pmatrix}=\begin{pmatrix}
		1-3x & [0]\\
		0& [1]
		\end{pmatrix}_.
	\end{align*}
	Let $a,b,c$ be in $\Z$ with
	  \begin{align*}
	  	\underbrace{\begin{pmatrix}
	  		a & [b]\\
	  		0& [c]
	  	\end{pmatrix}}_{\eqqcolon s}\begin{pmatrix}
	  		1-3x & [0]\\
	  		0& [1]
	  	\end{pmatrix}= \begin{pmatrix}
	  	a(1-3x) & [b]\\
	  	0& [c]
	  	\end{pmatrix}=0_R
	  \end{align*}
	  for all $z$ in $\Z$. Since $1-3z \neq 0$ for every $z$ in $\Z$ and $\Z$ is without zero divisors, $s$ must be the zero element of $R$. So $\ann_R^l(1_R-tr)=\{0_R\}$ for all $t$ in $R$.\\
	  Next, we will show that $r\notin \Deltahakmi(R)=\{x\in R ~\lvert~ \forall s\in R\colon \ann_R^{ri}(1_R-sx)=\{0_R\} \}$:
	  \begin{align*}
	  	1_R- \begin{pmatrix}
	  		1 & [0]\\
	  		0& [0]
	  	\end{pmatrix}\begin{pmatrix}
	  		3 & [0]\\
	  		0& [0]
	  	\end{pmatrix}&=\begin{pmatrix}
	  		-2 & [0]\\
	  		0& [1]
	  	\end{pmatrix} \quad \text{and}\\ \begin{pmatrix}
	  	-2 & [0]\\
	  	0& [1]
	  	\end{pmatrix}\begin{pmatrix}
	  	0 & [1]\\
	  	0& [0]
	  	\end{pmatrix}&=\begin{pmatrix}
	  	0 & [-2]\\
	  	0& [0]
	  	\end{pmatrix}=0_R.\\\intertext{Hence,}
	  	\ann_R^{ri}\left(1_R-\begin{pmatrix}
	  		1 & [0]\\
	  		0 & [0]
	  	\end{pmatrix}r\right)&\neq\{0_R\}_.
	  \end{align*}
	  Finally, we will show that $r\notin \nablahakmi(R)=\{x\in R ~\lvert~ \forall s\in R\colon (1_R-sx)R=R \}$. Since
	  \begin{align*}
	  	\begin{pmatrix}
	  		-2 & [0]\\
	  		0& [1]
	  	\end{pmatrix} \begin{pmatrix}
	  	x & [y]\\
	  	0& [z]
	  	\end{pmatrix}=\begin{pmatrix}
	  	-2x & [0]\\
	  	0& [z]
	  	\end{pmatrix}\neq 1_R
	  \end{align*}
	  for all $x,y,z$ in $\Z$, we have
	  \begin{align*}
	  	1_R \notin \left(1_R-\begin{pmatrix}
	  		1 & [0]\\
	  		0 & [0]
	  	\end{pmatrix}r\right) R.
	  \end{align*}
	\end{bsp}
	We also have $\nablahakmi(A)\subset\nablawelledual(A)=\Psi_A(\nablawelledual(R_R,A_R))\subset \tot(A)$ for each right $R$-module $A$. For the ring $R$ in \ref{bsp:Endbeispiel} holds $\nablawelledual(R)=\nablawelle(R)$ and $\nablawelle(R)\neq \Deltahakmi(R)$. Thus, also $\nablawelledual$ and $\Deltahakmi$ are distinct.
	\bibliography{Sources_nabla_welle}
	\begin{enumerate}
		\item[] N. Wittig, Institute of Mathematics, University of Augsburg, Augsburg, Germany\\
		e-mail: nickwittig@web.de
		\item[] W. Schneider, Institute of Mathematics, University of Augsburg, Augsburg, Germany\\
		e-mail: wolfgang.schneider@math.uni-augsburg.de
	\end{enumerate}
\end{document}